\documentclass[11pt]{article}
\usepackage[a4paper,margin=2.5cm]{geometry}
\usepackage{amsmath,amssymb,amsthm,mathtools}
\numberwithin{equation}{section}
\usepackage{hyperref}
\usepackage{enumitem}
\usepackage{xcolor}
\usepackage{microtype}

\hypersetup{colorlinks=true,linkcolor=blue,citecolor=blue,urlcolor=blue}
\newtheorem{proposition}{Proposition}[section]
\newtheorem{lemma}[proposition]{Lemma}
\newtheorem{theorem}[proposition]{Theorem}

\newtheorem{conjecture}[proposition]{Conjecture}
\newtheorem{definition}[proposition]{Definition}
\newtheorem*{uremark}{Remark} 
\newcommand{\D}{\mathbb D}
\newcommand{\T}{\mathbb T}
\newcommand{\Aut}{\operatorname{Aut}}
\newcommand{\Hol}{\operatorname{Hol}}
\newcommand{\Bloch}{\mathcal B}
\newcommand{\norm}[1]{\lVert #1\rVert}
\newcommand{\distBloch}[2]{\operatorname{dist}_{\Bloch}(#1,#2)}
\newcommand{\BM}{\mathrm{BMOA}}

\newif\ifshowrevised
\showrevisedfalse
\long\def\revised#1{\ifshowrevised{\color{red}#1}\else#1\fi}

\title{Weak Möbius-Invariant Spaces and Composition Operators}
\author{%
Guangfu Cao, \hskip5mm Li He$^1$, \hskip5mm Shuqing Zhang$^1$\\
School of Mathematics and Information Science,\\
Guangzhou University,\\
Guangzhou 510006, China\\
}
\date{}

\begin{document}
\maketitle
\footnotetext[1]{Corresponding authors.}
\begin{abstract}
\revised{Arazy, Fisher and Peetre introduced M\"obius-invariant seminormed spaces of analytic functions in \emph{M\"obius invariant function spaces} \cite{AFP1985}. Zhu recorded their question about the equivalence between boundedness of all composition operators and the inclusion of $H^\infty$ as Problem~4 in his problem list ``Ten Open Problems'' \cite{Zhu2016}. Conditions (a) and (d) in the AFP framework force the space to lie in the little Bloch space, which excludes the inclusion of $H^\infty$. Retaining (a)--(c) and dropping (d), we construct a space containing $H^\infty$ on which disk automorphisms act isometrically in the Bloch seminorm, but which fails to be invariant under composition with a suitable holomorphic self-map. We also prove that, under (a)--(c), if the space contains the constants and its seminorm vanishes on them, weak continuity of the induced orbit maps on the quotient by constants forces the space to lie in the little Bloch space. Finally, we study weak M\"obius-invariant subspaces of the Bloch space and give a finite-test characterization of the Bloch closure of $H^\infty$.}
\end{abstract}


\section{Introduction}\label{sec:intro}

Let $\D=\{z\in\mathbb C:|z|<1\}$ and $\T=\partial\D$. Denote by $\Aut(\D)$ the group of automorphisms of the disk and by $\Hol(\D,\D)$ the semigroup of holomorphic self-maps. For a holomorphic function $f$, define the Bloch seminorm and norm by
\[
 \beta(f)=\sup_{z\in\D}(1-|z|^2)|f'(z)|,
 \qquad
 \norm{f}_{\Bloch}=|f(0)|+\beta(f).
\]
The Bloch space is
\[
 \Bloch=\{f\in\Hol(\D):\beta(f)<\infty\}.
\]
\revised{The little Bloch space is defined by}
\[
 \Bloch_0=\left\{f\in\Bloch:(1-|z|^2)|f'(z)|\longrightarrow0\text{ as }|z|\to1\right\}.
\]

By the Schwarz--Pick inequality, for every $\varphi\in\Hol(\D,\D)$,
\[
 \beta(f\circ\varphi)\leq\beta(f).
\]
If $\tau\in\Aut(\D)$, then
\[
 1-|\tau(z)|^2=(1-|z|^2)|\tau'(z)|,
\]
and hence
\[
 \beta(f\circ\tau)=\beta(f).
\]
For background on the Bloch space, Möbius-invariant seminorms, and the Schwarz--Pick inequality, see \cite{ZhuBook}.

Arazy, Fisher and Peetre \cite{AFP1985} introduced the following class of Möbius-invariant seminormed spaces of holomorphic functions.
\begin{definition}[Möbius-invariant seminormed spaces]\label{def:AFP}
Let $G=\Aut(\D)$, and let $X$ be a linear space of holomorphic functions on the unit disk $\D$, equipped with a seminorm $\rho$. We call $X$ Möbius invariant if it satisfies the following conditions:
\begin{enumerate}[label=\textup{(\alph*)}]
  \item $X\subset\Bloch$, and there is a constant $A>0$, independent of $f$, such that
  \[
  \beta(f)\leq A\rho(f)\qquad(f\in X),
  \]
  where $\beta$ denotes the Bloch seminorm;
  \item \revised{$X/\ker\rho$, equipped with the norm induced by $\rho$, is a Banach space;}
  \item for every $\varphi \in G$ and $f\in X$, we have $f\circ \varphi\in X$, and there is a constant $C>0$, independent of both $f$ and $\varphi$, such that
  \[
  \rho(f\circ \varphi)\leq C\rho(f)\qquad(f\in X, \varphi\in G).
  \]
  If one can take $C=1$, then applying the same inequality to $\varphi^{-1}$ yields $\rho(f\circ \varphi)=\rho(f)$ for all $f\in X$ and $\varphi \in G$, and $X$ is called \emph{isometrically Möbius invariant};
  \item for each fixed $f\in X$, the orbit map
  \[
  G\ni \varphi \longmapsto f\circ \varphi \in X
  \]
  is continuous, where $G$ carries its usual topology and $X$ carries the topology induced by the seminorm $\rho$.
\end{enumerate}
\end{definition}
In his problem list ``Ten Open Problems'' \cite{Zhu2016}, distributed at the International Conference on Operator Theory, Jiaxing (China, August 2016), Zhu stated the following conjecture for seminormed spaces of holomorphic functions on the unit disk, attributing the question to Arazy, Fisher and Peetre \cite{AFP1985}.
\begin{conjecture}
Let $X$ be a seminormed space of holomorphic functions on the unit disk whose seminorm $\rho$ is invariant under every disk automorphism $\tau\in\Aut(\D)$, that is,
\begin{equation}
 \rho(f\circ\tau)=\rho(f)\qquad(f\in X).
 \label{eq:isometry}
\end{equation}
Under this assumption, the following two statements are equivalent:
\begin{enumerate}[label=\textup{(\roman*)}]
  \item For every holomorphic self-map $\varphi:\D\to\D$, the composition operator
  \[
    C_\varphi:X\to X,\qquad C_\varphi f=f\circ\varphi,
  \]
  is a bounded linear operator;
  \item $H^\infty\subset X$.
\end{enumerate}
\end{conjecture}
\revised{Theorem~\ref{thm:first-counterexample} disproves the implication (ii)$\Rightarrow$(i) by constructing a space $X$ containing $H^\infty$ that satisfies (a)--(c), with $\rho=\beta$ and the isometry \eqref{eq:isometry}, for which $C_\varphi(X)\not\subset X$ for a suitable holomorphic self-map $\varphi$. Proposition~\ref{prop:bloch0} below shows that (a) and (d) together force $X\subset\Bloch_0$, which excludes $H^\infty\subset X$. The proposition also provides an explicit function in $H^\infty\setminus\Bloch_0$.}
\begin{proposition}\label{prop:bloch0}Let $f\in\Bloch$. \revised{If the rotation orbit $t\mapsto f\circ R_t$, where $R_t(z)=e^{it}z$, is continuous at $t=0$ with respect to the Bloch seminorm $\beta$, then $f\in\Bloch_0$.} Consequently, every space satisfying conditions (a) and (d) of Definition~\ref{def:AFP} is contained in $\Bloch_0$. Moreover, $H^{\infty}\not\subset\Bloch_0$.\end{proposition}

\begin{proof}
Pass to the quotient of $\Bloch$ by the constants and use $\beta$ as the norm on this quotient. By hypothesis, the orbit map of the circle group, $t\mapsto[f\circ R_t]$, is continuous (continuity at $t=0$, together with $\beta(f\circ R_t)=\beta(f)$ and $R_{t+s}=R_t\circ R_s$, gives continuity at every $t$). Let $\sigma_N f$ denote the Fejér mean of $f$, namely
\[
 \sigma_N f(z)=\sum_{n=0}^{N}\left(1-\frac{n}{N+1}\right)a_nz^n,
 \qquad f(z)=\sum_{n=0}^\infty a_nz^n.
\]
Equivalently, $\sigma_N f$ is the convolution of the orbit $t\mapsto f\circ R_t$ with the Fejér kernel. By the Fejér theorem for continuous functions with values in a Banach space (the integrals being Bochner integrals), applied in the Banach space $\Bloch/\mathbb C$ (see \cite{RudinFA}), the Fejér means of a continuous orbit of the circle group converge to $[f]$ in the Bloch quotient norm. Thus $\sigma_N f\to f$ modulo constants in the Bloch seminorm. \revised{Each $\sigma_N f$ is a polynomial, and the closure of the polynomial classes in $\Bloch/\mathbb C$ is $\Bloch_0/\mathbb C$ (see \cite{ZhuBook}).} Hence $f\in\Bloch_0$.

If $X$ satisfies (a) and (d), then for every $f\in X$, condition (d) implies that the rotation orbit is continuous in $\rho$. By (a),
\[
 \beta (f\circ R_t-f)\leq A\rho(f\circ R_t-f)\longrightarrow0.
\]
Thus the preceding conclusion applies to every $f\in X$, and hence $X\subset\Bloch_0$.

For $n\in\mathbb Z$, set $x_n=\tanh n$, and let $\Theta$ be the Blaschke product with zeros $(x_n)$. The Blaschke condition holds because $\sum_{n\in\mathbb Z}(1-|x_n|)<\infty$. Since
\[
 \frac{|x_n-x_m|}{|1-x_mx_n|}=\tanh|n-m|,
 \qquad
 (1-x_n^2)|\Theta'(x_n)|=\prod_{m\ne n}\tanh|n-m|
 \geq\left(\prod_{k=1}^\infty\tanh k\right)^2>0,
\]
$\Theta\in H^\infty$ but $\Theta\notin\Bloch_0$. This shows that $H^{\infty}\not\subset\Bloch_0$.
\end{proof}
Moreover, the Bloch-norm closure of $H^\infty$ is a proper subspace of $\Bloch$: for instance $b_1=\log\frac1{1-z}\in\Bloch$ but $b_1\notin \overline{H^\infty}^{\,\Bloch}$ (this is proved in \S\ref{sec:weak}).

\revised{A space satisfying (a)--(d) with respect to a single seminorm $\rho$ cannot contain $H^\infty$. To study spaces containing $H^\infty$, we retain (b) and (c) and relax (d). If $X$ contains the constants, $\ker\rho=\mathbb C$, and the natural map $X/\mathbb C\to\Hol(\D)/\mathbb C$ is continuous, then (c) already implies (a), as shown in Theorem~\ref{thm:invariance-gives-bloch}. This continuity assumption holds in all the examples below. We call a pair $(X,\rho)$ satisfying (b) and (c) a \emph{weak M\"obius-invariant seminormed space}.}

\revised{The distinction between isometric Möbius invariance and continuity of the action is the subject of \cite{BaoZhu2021}.}
\section{\texorpdfstring{Weak Möbius-Invariant Seminormed Spaces}{Weak Möbius-Invariant Seminormed Spaces}}\label{sec:weak}
\subsection{\texorpdfstring{A counterexample when the orbit map is not strongly continuous}{A counterexample when the orbit map is not strongly continuous}}
\begin{lemma}\label{lem:radial-growth}
For every $f\in\Bloch$, $\zeta\in\T$, and $0<r<1$,
\[
 |f(r\zeta)-f(0)|
 \leq\frac{\beta(f)}2\log\frac{1+r}{1-r}.
\]
Consequently, if the limit
\[
 \lim_{r\uparrow1}\frac{f(r\zeta)}{\log\frac1{1-r}}=c
\]
exists, then
\begin{equation}
 \beta(f)\geq 2|c|.
 \label{eq:beta-lower}
\end{equation}
\end{lemma}

\begin{proof}
Integrating along the segment $t\mapsto t\zeta$ and using
$|f'(t\zeta)|\leq\beta(f)/(1-t^2)$, we obtain
\[
 |f(r\zeta)-f(0)|
 \leq\beta(f)\int_0^r\frac{dt}{1-t^2}
 =\frac{\beta(f)}2\log\frac{1+r}{1-r}.
\]
Moreover,
\[
 \frac{\log\frac{1+r}{1-r}}{\log\frac1{1-r}}\longrightarrow1,
 \qquad
 \frac{f(0)}{\log\frac1{1-r}}\longrightarrow0.
\]
Letting $r\uparrow1$ gives \eqref{eq:beta-lower}.
\end{proof}

\revised{For $b_1(z)=\log(1/(1-z))$, with the branch chosen to vanish at the origin, we first verify that $b_1\notin\overline{H^\infty}^{\,\Bloch}$.} Suppose, to the contrary, that $h_n\in H^\infty$ and $\norm{h_n-b_1}_{\Bloch}\to0$. Choose $n$ so large that $\beta(h_n-b_1)<1$ and $|(h_n-b_1)(0)|<1$. Applying the radial estimate above to $h_n-b_1$ along the positive real radius gives
\[
 |h_n(r)|\geq b_1(r)-|(h_n-b_1)(0)|-\frac{\beta(h_n-b_1)}2\log\frac{1+r}{1-r}
 \longrightarrow\infty\qquad(r\uparrow1),
\]
contradicting the boundedness of $h_n$. Hence $b_1\notin\overline{H^\infty}^{\,\Bloch}$.

For each $\eta\in\T$, let
\begin{equation}
 b_\eta(z)=\log\frac1{1-\overline\eta z}
 \label{eq:b-eta}
\end{equation}
be the analytic logarithm on $\D$ corresponding to the branch that vanishes at $z=0$. Define the linear space
\[
 A=H^\infty+\operatorname{span}\{b_\eta:\eta\in\T\},
\]
and let $X$ be its closure in the Bloch norm:
\[
 X=\overline{A}^{\,\Bloch}.
\]
Here $\operatorname{span}$ denotes the set of all finite linear combinations.
Throughout, for a subset $E\subset\Bloch$, set $\distBloch{f}{E}=\inf_{g\in E}\norm{f-g}_{\Bloch}$, using the full Bloch norm $\norm{f}_{\Bloch}=|f(0)|+\beta(f)$.
\begin{theorem}\label{thm:first-counterexample}
The space $X$ has the following properties:
\begin{enumerate}[label=\textup{(\roman*)}]
  \item $X$ is a closed linear subspace of $\Bloch$, and $H^\infty\subset X$;
  \item $X/\mathbb C$ is a Banach space when equipped with the norm induced by $\beta$;
  \item for every $\tau\in\Aut(\D)$, $C_\tau(X)=X$, and
  \[
    \beta(f\circ\tau)=\beta(f)\qquad(f\in X);
  \]
  \item there exists a holomorphic self-map $\varphi:\D\to\D$ such that
  \[
    C_\varphi(X)\not\subset X.
  \]
\end{enumerate}
Moreover, for
\[
 q(z)=\frac{1+z}{1-z},\qquad
 \varphi(z)=e^{-q(z)},\qquad
 b_1(z)=\log\frac1{1-z}
\]
one has $b_1\in X$, but
\begin{equation}
 \distBloch{b_1\circ\varphi}{X}=2.
 \label{eq:dist-two}
\end{equation}
\end{theorem}

\begin{proof}
Differentiating $b_\eta$ gives
\[
 b_\eta'(z)=\frac{\overline\eta}{1-\overline\eta z}.
\]
Using $1-|z|^2\leq 2|1-\overline\eta z|$, we obtain
\[
 \beta(b_\eta)\leq2.
\]
Taking $z=r\eta$ and letting $r\uparrow1$ shows that $\beta(b_\eta)=2$. \revised{For $h\in H^\infty$, apply the Schwarz--Pick inequality to $h/M$, where $M>\norm{h}_\infty$, and let $M\downarrow\norm{h}_\infty$. This gives $\beta(h)\leq\norm{h}_\infty$.} Thus $H^\infty\subset\Bloch$. Therefore $A\subset\Bloch$, and by definition $X$ is a closed subspace of the Bloch space containing $H^\infty$.

The kernel of $\beta$ is the set of constant functions, and $\mathbb C\subset H^\infty\subset X$. Let $([f_n])$ be a $\beta$-Cauchy sequence in $X/\mathbb C$. Choose representatives and set
\[
 g_n=f_n-f_n(0).
\]
Then $g_n\in X$, $g_n(0)=0$, and
\[
 \norm{g_n-g_m}_{\Bloch}=\beta(g_n-g_m)=\beta(f_n-f_m).
\]
Then $(g_n)$ is Cauchy in the Bloch norm. Since $\Bloch$ is complete and $X$ is closed, there exists $g\in X$ such that $g_n$ converges to $g$ in the Bloch norm. Hence $X/\mathbb C$ is complete with respect to $\beta$.

For $h\in H^\infty$, clearly $h\circ\tau\in H^\infty$. Fix $\eta\in\T$ and $\tau\in\Aut(\D)$, and let $\xi=\tau^{-1}(\eta)\in\T$. \revised{Writing $\tau(z)=e^{i\theta}(z-a)/(1-\overline a z)$ and using $\tau(\xi)=\eta$, we obtain a constant $c\neq0$ such that}
\[
 1-\overline\eta\tau(z)
 =c\frac{1-\overline\xi z}{1-\overline a z}.
\]
Choosing analytic logarithms in the disk gives
\[
 b_\eta\circ\tau=b_\xi+h_{\eta,\tau},
 \qquad h_{\eta,\tau}\in H^\infty.
\]
Thus $C_\tau(A)\subset A$. By the Möbius invariance of the Bloch seminorm stated in the Introduction, $C_\tau$ is an isometry in the Bloch seminorm. It is also bounded \revised{with respect to} the Bloch norm: by the radial estimate of Lemma~\ref{lem:radial-growth}, $|f(\tau(0))|\leq |f(0)|+\frac{\beta(f)}2\log\frac{1+|\tau(0)|}{1-|\tau(0)|}$, hence $\norm{f\circ\tau}_{\Bloch}\leq M_\tau\norm{f}_{\Bloch}$ with $M_\tau$ depending on $\tau$ only. Hence $C_\tau(X)\subset X$. Applying the same argument to $\tau^{-1}$ gives $C_\tau(X)=X$. Thus the isometry identity holds for all functions in $X$.

The Cayley transform $q(z)=(1+z)/(1-z)$ satisfies $\operatorname{Re}q(z)>0$, and therefore
\[
 |\varphi(z)|=|e^{-q(z)}|=e^{-\operatorname{Re}q(z)}<1.
\]
Thus $\varphi\in\Hol(\D,\D)$. Set
\[
 F_{\varphi}=b_1\circ\varphi
 =\log\frac1{1-e^{-q(z)}}.
\]
Since $\Bloch$ is closed under composition, $F_{\varphi}\in\Bloch$ and $\beta(F_{\varphi})\leq\beta(b_1)=2$.

For each $k\in\mathbb Z$, let
\[
 \zeta_k=\frac{2\pi i k-1}{2\pi i k+1}.
\]
Then $|\zeta_k|=1$, the points are pairwise distinct, and $q(\zeta_k)=2\pi i k$, so $\varphi(\zeta_k)=1$. Since $\zeta_k\neq1$, $q$ is holomorphic in a neighborhood of $\zeta_k$, and
\[
 \varphi'(\zeta_k)=-q'(\zeta_k)e^{-q(\zeta_k)}=-q'(\zeta_k)\neq0.
\]
\revised{Expanding $\varphi$ along the radius $r\mapsto r\zeta_k$ gives}
\[
 \revised{1-\varphi(r\zeta_k)=(1-r)\bigl(d_k+O(1-r)\bigr),
 \qquad d_k=\zeta_k\varphi'(\zeta_k)=\frac{1+(2\pi k)^2}{2}>0.}
\]
\revised{Since $\operatorname{Re}(1-\varphi(z))>0$ on $\D$, the principal branch of the logarithm applies, so $F_{\varphi}=-\operatorname{Log}(1-\varphi)$; moreover $d_k+O(1-r)$ stays in the right half-plane for $r$ close to $1$, which yields}
\[
 \revised{F_{\varphi}(r\zeta_k)=\log\frac1{1-r}-\operatorname{Log}d_k+O(1-r).}
\]
\revised{Hence}
\begin{equation}
 \lim_{r\uparrow1}
 \frac{F_{\varphi}(r\zeta_k)}{\log\frac1{1-r}}=1
 \qquad(k\in\mathbb Z).
 \label{eq:Fphi-asymptotic}
\end{equation}

Take any $g\in A$ and write
\[
 g=h+\sum_{j=1}^m c_jb_{\eta_j},
 \qquad h\in H^\infty.
\]
Since $\{\zeta_k:k\in\mathbb Z\}$ is infinite whereas $\{\eta_1,\ldots,\eta_m\}$ is finite, choose $k$ such that $\zeta_k\neq\eta_j$ for all $j$. Then $h$ is bounded, and each $b_{\eta_j}(r\zeta_k)$ has a finite limit as $r\uparrow1$. Therefore
\begin{equation}
 \lim_{r\uparrow1}
 \frac{g(r\zeta_k)}{\log\frac1{1-r}}=0.
 \label{eq:g-vanishes}
\end{equation}
Combining \eqref{eq:Fphi-asymptotic} and \eqref{eq:g-vanishes}, we obtain
\[
 \lim_{r\uparrow1}
 \frac{(F_{\varphi}-g)(r\zeta_k)}{\log\frac1{1-r}}=1.
\]
By the lemma,
\[
 \beta(F_{\varphi}-g)\geq2.
\]
This lower bound holds for every $g\in A$. Although the chosen $k$ depends on $g$, the constant $2$ does not. Hence
\[
 \distBloch{F_{\varphi}}{A}\geq2.
\]
On the other hand, the constant function $F_{\varphi}(0)$ belongs to $H^\infty\subset A$, and $\beta(F_{\varphi})\leq2$. Hence
\[
 \distBloch{F_{\varphi}}{A}
 \leq\norm{F_{\varphi}-F_{\varphi}(0)}_{\Bloch}=\beta(F_{\varphi})\leq2.
\]
We conclude that $\distBloch{F_{\varphi}}{A}=2$. Since the distance to a set equals the distance to its closure,
\[
 \distBloch{F_{\varphi}}{X}=2.
\]
This proves \eqref{eq:dist-two}, and in particular $F_{\varphi}\notin X$. But $b_1\in A\subset X$ and $C_\varphi b_1=F_{\varphi}$, so $C_\varphi(X)\not\subset X$.

\revised{Equipped with $\rho=\beta$, the space $X$ satisfies (a)--(c) with $A=C=1$ and the isometry \eqref{eq:isometry}. Thus the implication (ii)$\Rightarrow$(i) in Conjecture~1.2 fails. Since $H^\infty\subset X$ and $H^\infty\not\subset\Bloch_0$, Proposition~\ref{prop:bloch0} implies that (d) fails for $X$. Theorem~\ref{thm:weak-continuity} below shows that its orbit map is not even weakly continuous.}
\end{proof}

\begin{uremark}
\revised{Suppose that $Y$ satisfies (a)--(d) and is invariant under composition with every holomorphic self-map of $\D$. If $Y$ contains a nonconstant function, the local inverse argument in the first two paragraphs of the proof of Theorem~\ref{thm:bloch-necessary-minimal} yields $\mathrm{id}\in Y$ and hence $H^\infty\subset Y$. Those steps use only linearity and composition invariance. This contradicts Proposition~\ref{prop:bloch0}, which gives $Y\subset\Bloch_0$. Therefore $Y=\{0\}$ or $Y=\mathbb C$. For both spaces, (i) holds and (ii) fails. For every space satisfying (a)--(d) that contains a nonconstant function, both (i) and (ii) fail, so their equivalence holds vacuously. For example, $(\Bloch_0,\beta)$ satisfies (a)--(d) and \eqref{eq:isometry}, but the self-map $\Theta$ in Proposition~\ref{prop:bloch0} satisfies $C_\Theta\mathrm{id}=\Theta\notin\Bloch_0$.}
\end{uremark}
\subsection{\texorpdfstring{Weak continuity of the orbit map forces $X\subset\Bloch_0$}{Weak continuity of the orbit map forces X to be contained in the little Bloch space}}

\revised{Weak continuity of the orbit map also forces $X\subset\Bloch_0$ under conditions (a)--(c), and hence excludes $H^\infty\subset X$.}
\begin{theorem}\label{thm:weak-continuity}
Let $X$ be a linear space of holomorphic functions on $\D$ satisfying conditions (a)--(c) of Definition~\ref{def:AFP} with a seminorm $\rho$, and assume that $\mathbb C\subset X$ and that $\rho|_{\mathbb C}=0$. Suppose moreover that, for every fixed $f\in X$, the orbit map
\[
 \Aut(\D) \ni \tau \longmapsto [f\circ\tau] \in X/\mathbb C
\]
is continuous with respect to the weak topology $\sigma(X/\mathbb C,(X/\mathbb C)^*)$ associated with the norm on $X/\mathbb C$ induced by $\rho$. Then
\[
 X\subset\Bloch_0.
\]
Consequently, no such space can contain $H^\infty$.
\end{theorem}

\begin{proof}
Let $\widehat X=X/\mathbb C$, equipped with the norm
\[
 \|[f]\|_{\widehat X}=\rho(f).
\]
By condition (a), $\rho(f)=0$ implies $\beta(f)=0$, hence $f$ is constant; since $\rho$ vanishes on $\mathbb C$, the kernel of $\rho$ is therefore exactly $\mathbb C$, so that $\|[f]\|_{\widehat X}=\rho(f)$ is a norm. By condition (b), $\widehat X$ is a Banach space.

Let $\widehat{\Bloch}=\Bloch/\mathbb C$, equipped with the norm
\[
 \|[f]\|_{\widehat{\Bloch}}=\beta(f).
\]
Condition (a) gives a bounded linear map
\[
 J:\widehat X\longrightarrow\widehat{\Bloch},
 \qquad J([f])=[f],
\]
because
\[
 \|J([f])\|_{\widehat{\Bloch}}=\beta(f)\leq A\rho(f)=A\|[f]\|_{\widehat X}.
\]

Fix $f\in X$ and write $R_t(z)=e^{it}z$. Only the circle subgroup of $\Aut(\D)$ is used below, since $\Aut(\D)$ itself is not compact. The assumed weak continuity of the orbit implies that, for every $\Lambda\in\widehat X^*$, the scalar function
\[
 t\longmapsto \Lambda([f\circ R_t])
\]
is continuous on the circle. Let $F_N$ denote the $N$th Fejér kernel and define the Fejér averages by
\[
 [\sigma_N f]
 =\frac1{2\pi}\int_{-\pi}^{\pi}F_N(t)[f\circ R_t]\,dt.
\]
\revised{Choose a countable dense set $\{t_j:j\ge1\}$ in the circle, and let $Y$ be the norm-closed linear span of $\{[f\circ R_{t_j}]:j\ge1\}$ in $\widehat X$. Then $Y$ is separable and weakly closed. For each $t$, weak continuity implies that $[f\circ R_t]$ is a weak limit of elements of this set, so the entire orbit lies in $Y$. The orbit map is weakly measurable and has separable range, hence is strongly measurable by the Pettis measurability theorem. Condition (c) gives $\rho(f\circ R_t)\le C\rho(f)$, uniformly in $t$. Thus the orbit map and its products with the Fej\'er kernels are Bochner integrable in $\widehat X$ (see \cite{DiestelUhl}).} Since $J$ is bounded and the evaluations $[g]\mapsto g(z)-g(0)$ are continuous on $\widehat{\Bloch}$ by the radial estimate, this integral is computed pointwise modulo additive constants, and one has
\[
 \sigma_N f(z)=\sum_{n=0}^{N}\left(1-\frac{n}{N+1}\right)a_nz^n,
 \qquad f(z)=\sum_{n=0}^{\infty}a_nz^n,
\]
so each $\sigma_N f$ is a polynomial.

For every $\Lambda\in\widehat X^*$, the scalar Fejér theorem gives
\[
 \Lambda([\sigma_N f])\longrightarrow\Lambda([f]).
\]
Thus
\[
 [\sigma_N f]\rightharpoonup[f]
 \qquad\text{in }\widehat X.
\]
Since $J$ is bounded, it is weak-to-weak continuous. Consequently,
\[
 [\sigma_N f]\rightharpoonup[f]
 \qquad\text{in }\widehat{\Bloch}.
\]

The closure of the polynomials in the Bloch seminorm is the little Bloch space. Equivalently, the subspace
\[
 \widehat{\Bloch}_0=\Bloch_0/\mathbb C
\]
is a norm-closed linear subspace of $\widehat{\Bloch}$ containing every $[\sigma_N f]$. Norm-closed linear subspaces of a Banach space are weakly closed. Therefore $[f]\in\widehat{\Bloch}_0$, which means that $f\in\Bloch_0$.

Since $f\in X$ was arbitrary, $X\subset\Bloch_0$.

Finally, $H^\infty\not\subset\Bloch_0$, as was shown in the proof of Proposition~\ref{prop:bloch0}. Thus $H^\infty\not\subset X$.
\end{proof}

\section{\texorpdfstring{\revised{Weak Möbius invariant subspaces of the Bloch space}}{Weak Möbius invariant subspaces of the Bloch space}}
\revised{In this section, the term weak M\"obius invariance refers to conditions (b) and (c), as defined in the Introduction. For each space considered below, invariance under disk automorphisms and the corresponding seminorm estimates are stated explicitly.}
Recall that a function $f\in H^2$ belongs to $\BM$ if
\[
 \|f\|_{*,2}=\sup_{a\in\D}\|f\circ\sigma_a-f(a)\|_{H^2}<\infty,
\]
where $\sigma_a(z)=\frac{a-z}{1-\overline a z}$ is the involutive automorphism of $\D$ interchanging $0$ and $a$. \revised{This is a standard M\"obius-invariant seminorm on $\BM$}, and together with $|f(0)|$ it gives a norm. By Littlewood's subordination principle for $H^2$, if $\omega:\D\to\D$ is holomorphic and $\omega(0)=0$, then $\|g\circ\omega\|_{H^2}\leq\|g\|_{H^2}$.

The following consequence of the continuity of the natural map $X/\mathbb C\to\Hol(\D)/\mathbb C$ will be useful.
\begin{theorem}\label{thm:invariance-gives-bloch}
Suppose that $X$ contains the constants, that $f\circ\tau\in X$ for all $f\in X$ and $\tau\in\Aut(\D)$, that $X/\mathbb C$ is a normed space with the norm induced by a seminorm $\rho$ vanishing on $\mathbb C$, and that the natural map
\[
 X/\mathbb C\longrightarrow\Hol(\D)/\mathbb C
\]
is continuous, where the space on the right is equipped with the quotient topology induced by locally uniform convergence. If there is a constant $M$, independent of $f$ and $\tau$, such that
\[
 \rho(f\circ\tau)\le M\rho(f),\qquad f\in X,\quad\tau\in\Aut(\D),
\]
then there is a constant $A$ depending only on $X$ and on the continuity of this natural map such that
\[
 \beta(f)\le AM\rho(f),\qquad f\in X.
\]
In particular, $X/\mathbb C$ embeds continuously into $\Bloch/\mathbb C$; if $X$ is equipped with the norm $|f(0)|+\rho(f)$, then $X$ embeds continuously into $\Bloch$.
\end{theorem}
\begin{proof}
The functional $f\mapsto f'(0)$ is continuous for locally uniform convergence and vanishes on constants. By continuity of the natural map, there is an $A>0$ such that $|f'(0)|\le A\rho(f)$. Applying this estimate to $f\circ\sigma_a$ gives
\[
 (1-|a|^2)|f'(a)|=|(f\circ\sigma_a)'(0)|
 \le A\rho(f\circ\sigma_a)\le AM\rho(f).
\]
Taking the supremum over $a$ proves the assertion. \revised{Equipping $X$ with the norm $|f(0)|+\rho(f)$ therefore gives a continuous embedding into $\Bloch$.}
\end{proof}
\revised{Under the hypotheses of Theorem~\ref{thm:invariance-gives-bloch}, the uniform estimate in (c) and continuity of the natural quotient map imply (a).} \revised{We therefore study subspaces of the Bloch space that are invariant under disk automorphisms.}

For an analytic function space $Y\subset\Bloch$, let $\overline{Y}^{\Bloch}$ denote its closure in the Bloch norm. \revised{Several important subspaces of the Bloch space that are invariant under disk automorphisms arise in this way.} It is well known that the Bloch-norm closure of the set $\operatorname{Pol}$ of analytic polynomials is the little Bloch space $\Bloch_0$ (see \cite{ZhuBook}).

Jones \cite{Jones} gave a level-set characterization of the Bloch closure of BMOA, and Ghatage--Zheng \cite{GhatageZheng} provided a complete proof. Set
\[
 \Omega_\varepsilon(f)=\{z\in\D:(1-|z|^2)|f'(z)|\ge\varepsilon\}.
\]
\revised{Here and below, $dA$ denotes Lebesgue area measure on $\D$.} Then $f\in\overline{\BM}^{\Bloch}$ if and only if, for every $\varepsilon>0$, the measure
\[
 \frac{\chi_{\Omega_\varepsilon(f)}(z)}{1-|z|^2}\,dA(z)
\]
is a Carleson measure. Equivalently,
\[
 \sup_{a\in\D}\int_{\Omega_\varepsilon(f)}
 \frac{1-|\sigma_a(z)|^2}{(1-|z|^2)^2}\,dA(z)<\infty.
\]
The Carleson constant is allowed to depend on $\varepsilon$; see \cite{GhatageZheng}.

Monreal Galán and Nicolau characterized the Bloch-norm closure of $H^p\cap\Bloch$ for $1<p<\infty$ by an integral condition involving derivative level sets \cite{MonrealNicolau}. \revised{Their theorem covers $1<p<\infty$. The endpoint $p=\infty$, corresponding to $H^\infty\cap\Bloch=H^\infty$, is addressed below by a finite-test criterion (Theorem~\ref{thm:boundary-kernel-W}).}

Let
\[
 W=\overline{H^\infty}^{\Bloch}.
\]
The study of $W$ goes back to Anderson, Clunie and Pommerenke \cite{AndersonCluniePommerenke}, and the problem of characterizing $W$ was later restated by Limani and Nicolau \cite{LimaniNicolau}. Although $H^\infty\subset\BM$, and hence $W\subset\overline{\BM}^{\Bloch}$, the Carleson-measure criterion for the BMOA closure does not characterize $W$ (indeed, $b_1=\log\frac1{1-z}$ belongs to $\BM$ but not to $W$, as shown in \S\ref{sec:weak}, so that \revised{$W\subsetneq Z$, where $Z=\overline{\BM}^{\,\Bloch}$ denotes the Bloch closure of $\BM$}; see also Theorem~\ref{thm:large}). The following theorem gives a finite-test characterization of $W$.

Let $dm$ denote normalized Lebesgue measure on $\T$. We identify $H^1$ isometrically with its boundary-value space and regard it as a closed subspace of $L^1(\T,dm)$. Let
\[
 H^1_0=\{g\in H^1:g(0)=0\}.
\]
For a finite point sequence $\mathbf z=(z_1,\ldots,z_N)\in\D^N$ and a complex sequence $\boldsymbol\lambda=(\lambda_1,\ldots,\lambda_N)$, define
\[
 K_{\mathbf z,\boldsymbol\lambda}(\zeta)
 =\sum_{j=1}^N\lambda_j(1-|z_j|^2)
 \frac{\zeta}{(\zeta-z_j)^2},\qquad \zeta\in\T,
\]
and
\[
 D(\mathbf z,\boldsymbol\lambda)
 =\operatorname{dist}_{L^1(\T)}(K_{\mathbf z,\boldsymbol\lambda},H^1_0)
 =\inf_{g\in H^1_0}\int_{\T}|K_{\mathbf z,\boldsymbol\lambda}-g|\,dm.
\]
The characterization below is a quantitative form of Hahn--Banach duality: the size of a finite test $L$ is measured by its norm on the unit ball of $H^\infty$, and the distance to $W$ is recovered as the largest possible value of $|L(f)|$ over tests whose action on $H^\infty$ is nearly trivial.
\begin{theorem}\label{thm:boundary-kernel-W}
For each finite data set $(\mathbf z,\boldsymbol\lambda)$, put
\[
 L(f)=\sum_{j=1}^N\lambda_j(1-|z_j|^2)f'(z_j),\qquad
 d(L)=D(\mathbf z,\boldsymbol\lambda).
\]
Let $\mathcal L$ be the collection of all finite tests satisfying $\sum_{j=1}^N|\lambda_j|\le1$ (the zero test is included). For $f\in\Bloch$,
\begin{equation}\label{eq:finite-test-distance-W}
 \operatorname{dist}_{\Bloch}(f,W)
 =\lim_{\delta\downarrow0}\ \sup_{\substack{L\in\mathcal L\\d(L)\le\delta}}|L(f)|.
\end{equation}
In particular, $f\in W$ if and only if, for every sequence $L_n\in\mathcal L$, the implication $d(L_n)\to0$ entails $L_n(f)\to0$.
\end{theorem}
\begin{proof}
We use the duality between $L^1(\T)$ and $L^\infty(\T)$. The annihilator of $H^1_0$ in $L^\infty(\T)$ is precisely $H^\infty$ (for the bilinear duality pairing $\langle K,\psi\rangle=\int_\T K\psi\,dm$, in which no conjugation enters); equivalently, $H^1_0$ is the pre-annihilator of $H^\infty$ in $L^1(\T)$. Therefore, by the Hahn--Banach theorem and the Cauchy formula,
\begin{equation}\label{eq:kernel-dual}
 D(\mathbf z,\boldsymbol\lambda)
 =\sup_{\substack{h\in H^\infty\\\|h\|_\infty\le1}}
 \left|\int_{\T}h(\zeta)K_{\mathbf z,\boldsymbol\lambda}(\zeta)\,dm(\zeta)\right|
 =\sup_{\substack{h\in H^\infty\\\|h\|_\infty\le1}}
 \left|\sum_{j=1}^N\lambda_j(1-|z_j|^2)h'(z_j)\right|.
\end{equation}

In other words, $D(\mathbf z,\boldsymbol\lambda)$ is the operator norm of the restriction of $L$ to $H^\infty$.

Let $q_\delta(f)$ denote the supremum in \eqref{eq:finite-test-distance-W}, taken for a fixed $\delta$, and set $q(f)=\lim_{\delta\downarrow0}q_\delta(f)$. Since $|L(f)|\le\beta(f)$ for every $L\in\mathcal L$, and the zero test belongs to every class over which the supremum is taken, we have $0\le q_\delta(f)\le\beta(f)$ for every $\delta>0$; \revised{since $q_\delta(f)$ is nondecreasing as a function of $\delta$}, the limit $q(f)$ is well defined and finite. By \eqref{eq:kernel-dual}, for every $h\in H^\infty$ and $L\in\mathcal L$,
\[
 |L(f)|\le\beta(f-h)+\|h\|_\infty d(L).
\]
Taking the supremum over tests with $d(L)\le\delta$ and then letting $\delta\downarrow0$ gives $q(f)\le\beta(f-h)$. Since constants belong to $H^\infty$, adding $f(0)-h(0)$ to $h$ makes $f-h$ vanish at the origin without changing its Bloch seminorm. Thus, with the Bloch norm,
\[
 q(f)\le\inf_{h\in H^\infty}\beta(f-h)
 =\operatorname{dist}_{\Bloch}(f,W).
\]

Conversely, fix $a>q(f)$. Choose $\delta>0$ such that $q_\delta(f)<a$, and set $M=\beta(f)/\delta$. If $L\in\mathcal L$ and $d(L)\le\delta$, then $|L(f)|<a$, while if $d(L)>\delta$, then
\[
 |L(f)|\le\beta(f)\le M d(L).
\]
Hence $|L(f)|\le a+M d(L)$ for every $L\in\mathcal L$. By homogeneity, for arbitrary finite data,
\begin{equation}\label{eq:boundary-kernel-W}
 \left|\sum_{j=1}^N\lambda_j(1-|z_j|^2)f'(z_j)\right|
 \le a\sum_{j=1}^N|\lambda_j|+M D(\mathbf z,\boldsymbol\lambda).
\end{equation}

For fixed $a,M\ge0$, estimate \eqref{eq:boundary-kernel-W} holds for all finite data if and only if there is a single $h\in H^\infty$ such that $\|h\|_\infty\le M$ and $\beta(f-h)\le a$.

If such an $h$ exists, applying the triangle inequality to $f=(f-h)+h$ and using \eqref{eq:kernel-dual} gives the estimate. Conversely, assume the estimate. Fix $N$ and $z_1,\ldots,z_N$, and put
\[
 v=\bigl((1-|z_j|^2)f'(z_j)\bigr)_{j=1}^N\in\mathbb C^N,
\]
\[
 A_M=\left\{\bigl((1-|z_j|^2)h'(z_j)\bigr)_{j=1}^N:
 h\in H^\infty,\ \|h\|_\infty\le M\right\}.
\]
The set $A_M$ is the image of the ball $\{h\in H^\infty:\norm{h}_\infty\le M\}$ under the continuous map $h\mapsto\bigl((1-|z_j|^2)h'(z_j)\bigr)_{j=1}^N$; by Montel's theorem this ball is relatively compact for the topology of locally uniform convergence, and it is closed, since a locally uniform limit of functions bounded by $M$ is again bounded by $M$. Hence $A_M$ is a compact convex balanced subset of $\mathbb C^N$. Let $B_\infty$ be the closed unit ball of $\ell^\infty_N$. If $v\notin A_M+aB_\infty$, the finite-dimensional real separation theorem gives complex numbers $\lambda_1,\ldots,\lambda_N$ such that
\[
 \operatorname{Re}\sum_{j=1}^N\lambda_jv_j>
 \sup_{u\in A_M}\operatorname{Re}\sum_{j=1}^N\lambda_ju_j
 +a\sum_{j=1}^N|\lambda_j|.
\]
Since $A_M$ is balanced, the supremum of $\operatorname{Re}\sum_{j=1}^N\lambda_ju_j$ over $u\in A_M$ equals the supremum of $\bigl|\sum_{j=1}^N\lambda_ju_j\bigr|$, and by \eqref{eq:kernel-dual} this last supremum equals $M D(\mathbf z,\boldsymbol\lambda)$; this contradicts \eqref{eq:boundary-kernel-W}. Hence $v\in A_M+aB_\infty$. Thus, for every finite sequence of points, there is an $h\in H^\infty$ with $\|h\|_\infty\le M$ and
\[
 (1-|z_j|^2)|f'(z_j)-h'(z_j)|\le a,
 \qquad 1\le j\le N.
\]

Choose a countable dense sequence $(a_j)$ in $\D$, and for the first $N$ points choose a corresponding function $h_N$. Since $\|h_N\|_\infty\le M$ independently of $N$, Montel's theorem gives a locally uniformly convergent subsequence whose limit $h\in H^\infty$ satisfies $\|h\|_\infty\le M$. Passing to the limit at each fixed $j$, and then using density and continuity, gives $\beta(f-h)\le a$.

Applying this conclusion to the above choices of $a$ and $M$, and using $\operatorname{dist}_{\Bloch}(f,W)=\inf_{h\in H^\infty}\beta(f-h)$, yields $\operatorname{dist}_{\Bloch}(f,W)\le a$. Letting $a\downarrow q(f)$ proves \eqref{eq:finite-test-distance-W}.

Finally, $f\in W$ if and only if $q(f)=0$. If $q(f)=0$, the sequential criterion follows directly from the definition of the supremum. If $q(f)>0$, for every $n$ one can choose $L_n\in\mathcal L$ with $d(L_n)\le1/n$ and $|L_n(f)|>q(f)/2$, so the sequential criterion fails. This proves the theorem.
\end{proof}

\begin{uremark}
Formula \eqref{eq:finite-test-distance-W} is a quantitative form of the Hahn--Banach theorem applied to the pair $(\Bloch,W)$, the role of \eqref{eq:kernel-dual} being that the norm of a test on $H^\infty$ can be computed exactly. For instance, if $f\in H^\infty$, then $|L(f)|\le\|f\|_\infty d(L)$ for every $L\in\mathcal L$, so the right-hand side of \eqref{eq:finite-test-distance-W} vanishes, as it should.
\end{uremark}
\revised{The following theorem identifies $W$ as the smallest closed linear subspace of $\Bloch$ that contains a nonconstant function and is invariant under composition with every holomorphic self-map of $\D$.}
\begin{theorem}\label{thm:bloch-necessary-minimal}
Let $X$ be a closed linear subspace of $\Bloch$ such that $C_\varphi(X)\subset X$ for every holomorphic self-map $\varphi:\D\to\D$. If $X$ contains a nonconstant function, then
\[
 W\subset X,
\]
and consequently $\mathbb C\subset X$ and $H^\infty\subset X$.
\revised{Moreover, $W$ is invariant under composition with every holomorphic self-map of $\D$. For every disk automorphism $\tau$, one has $C_\tau(W)=W$ and $\beta(f\circ\tau)=\beta(f)$ for all $f\in W$. Thus $W$ is the smallest closed linear subspace of $\Bloch$ that contains a nonconstant function and is invariant under composition with every holomorphic self-map of $\D$.}
\end{theorem}
\begin{proof}
Take a nonconstant $f\in X$, and choose $a\in\D$ with $f'(a)\ne0$. By the local inverse theorem, $f$ has a local holomorphic inverse branch $g$ near $f(a)$ whose values lie in $\D$. Choose $\delta>0$ sufficiently small that
\[
 \psi(z)=g\bigl(f(a)+\delta z\bigr),\qquad z\in\D,
\]
is a holomorphic self-map of $\D$. Then $f\circ\psi=f(a)+\delta z\in X$. Since $f(a)$ is obtained by composing $f$ with the constant map taking the value $a$, we have $f(a)\in X$, and hence the identity function $z$ belongs to $X$.

If $h\in H^\infty$ and $\|h\|_\infty<M$, then $h/M$ is a holomorphic self-map of $\D$, and therefore $h/M=C_{h/M}\,\mathrm{id}\in X$, where $\mathrm{id}$ denotes the identity function. By linearity, $H^\infty\subset X$, and closedness gives $W\subset X$.

For every holomorphic self-map $\varphi$, the Schwarz--Pick inequality and the radial estimate of Lemma~\ref{lem:radial-growth} show that $C_\varphi$ is bounded on $\Bloch$. Since it maps $H^\infty$ into itself and is bounded on $\Bloch$ in the full norm, it maps $W=\overline{H^\infty}^{\,\Bloch}$ into itself. \revised{For each disk automorphism $\tau$, applying this inclusion to $\tau^{-1}$ gives $C_\tau(W)=W$, and the Bloch seminorm identity gives $\beta(f\circ\tau)=\beta(f)$. The minimality follows from the preceding inclusion $W\subset X$.}
\end{proof}
\begin{uremark}
\revised{The little Bloch space $\Bloch_0$ is invariant under disk automorphisms and satisfies $\beta(f\circ\tau)=\beta(f)$. It contains nonconstant functions and does not contain $W$. Thus invariance under disk automorphisms alone is insufficient for the conclusion of Theorem~\ref{thm:bloch-necessary-minimal}. Indeed, the identity function belongs to $\Bloch_0$, whereas $C_\Theta\mathrm{id}=\Theta\notin\Bloch_0$ for the Blaschke product $\Theta$ of Proposition~\ref{prop:bloch0}.}
\end{uremark}

\revised{Another important subspace of $\Bloch$ is the Bloch-norm closure $Z=\overline{\BM}^{\,\Bloch}$ of $\BM$, already denoted by $Z$ above.} This space is closed under composition.
\begin{lemma}\label{lem:bmoa}
For every holomorphic self-map $\varphi$ and every $f\in\BM$, one has $f\circ\varphi\in\BM$ and
\[
 \|f\circ\varphi\|_{*,2}\le\|f\|_{*,2}.
\]
Equality holds when $\varphi$ is an automorphism of the disk. Moreover, $\beta(f)\le\|f\|_{*,2}$.
\end{lemma}
\begin{proof}
Fix $a\in\D$, put $\xi=\varphi(a)$, and let $\omega=\sigma_{\xi}\circ\varphi\circ\sigma_a$. Then $\omega(0)=0$ and
\[
 f\circ\varphi\circ\sigma_a-f(\varphi(a))
 = (f\circ\sigma_{\xi}-f(\xi))\circ\omega.
\]
Littlewood's subordination principle and the supremum over $a$ give the desired inequality. Applying the inequality to an automorphism and its inverse gives equality.

The estimate for the first Taylor coefficient in $H^2$ gives
\[
 (1-|a|^2)|f'(a)|=|(f\circ\sigma_a)'(0)|
 \le \|f\circ\sigma_a-f(a)\|_{H^2}.
\]
Hence $\beta(f)\le\|f\|_{*,2}$. \revised{(The same radial estimate, namely $|f(\varphi(0))|\le|f(0)|+\frac{\beta(f)}2\log\frac{1+|\varphi(0)|}{1-|\varphi(0)|}$, combined with the contractivity of $C_\varphi$ on the Bloch seminorm, shows that $C_\varphi$ is bounded on $\Bloch$ in the full norm with a bound depending only on $|\varphi(0)|$; this is used in Theorem~\ref{thm:large}.)}
\end{proof}

Let $b_1(z)=\log\frac1{1-z}$ and $b=b_1$. \revised{We shall show in Theorem~\ref{thm:four-terms} that every function in $\BM$ is, up to an additive constant, a linear combination of at most four compositions of $b$ with holomorphic self-maps of $\D$. The proof uses the analytic Fefferman--Stein decomposition \cite[Theorem A$'$]{CimaSchober} and \cite{FeffermanStein}.}
We shall use the following notation. Let $E_0=H^\infty/\mathbb C$, equipped with the quotient norm $\|[f]\|_{E_0}=\inf_{c\in\mathbb C}\|f-c\|_\infty$; let $E_1=\BM/\mathbb C$, equipped with the norm $\|[f]\|_{E_1}=\|f\|_{*,2}$; let $F=\overline{E_0}^{\,E_1}$ be the closure of $E_0$ in $E_1$; and let $E_b\subset E_1$ be the closed linear span in $E_1$ of the composition orbit $\{b\circ\varphi:\varphi\in\Hol(\D,\D)\}$. Then $F$ and $E_1$ are Banach spaces contained in $\Hol(\D)/\mathbb C$, and $F\hookrightarrow E_1$.
\begin{theorem}\label{thm:four-terms}
For every $f\in\BM$, there exist holomorphic self-maps $\varphi_1,\ldots,\varphi_4$ of $\D$, complex constants $c_1,\ldots,c_4$, and a constant $c$ such that
\[
 f=c+\sum_{j=1}^4c_j\,b\circ\varphi_j.
\]
In particular, $E_b=E_1$ and $F\subsetneq E_b$.
\end{theorem}
\begin{proof}
Let $h$ be holomorphic and suppose that $\sup_{z\in\D}|\operatorname{Im}h(z)|<\infty$. Choose $t>0$ so that
\[
 |t\operatorname{Im}h(z)|<\pi/2\qquad(z\in\D).
\]
Then $w=e^{th}$ has strictly positive real part, and
\[
 \varphi=\frac{w-1}{w+1}
\]
and $-\varphi$ are holomorphic self-maps of $\D$. Since $1-\varphi=2/(1+w)$ and $1+\varphi=2w/(1+w)$,
\[
 \exp\bigl(b\circ\varphi-b\circ(-\varphi)\bigr)
 =\frac{1+\varphi}{1-\varphi}=w=e^{th}.
\]
\revised{To identify the logarithm branches, let $\operatorname{Log}$ denote the principal logarithm and consider
\[
 H(w)=\operatorname{Log}\frac{2w}{1+w}
      -\operatorname{Log}\frac{2}{1+w},\qquad \operatorname{Re}w>0.
\]
Both arguments of $\operatorname{Log}$ lie in the right half-plane. Thus $H$ is holomorphic there, $e^{H(w)}=w$, and $H(1)=0$, which gives $H(w)=\operatorname{Log}w$. Since $|t\operatorname{Im}h|<\pi/2$, we have $\operatorname{Log}(e^{th})=th$. Therefore $b\circ\varphi-b\circ(-\varphi)=th$, and}
\begin{equation}
 h=\frac1t\bigl(b\circ\varphi-b\circ(-\varphi)\bigr).
 \label{eq:h-two-terms}
\end{equation}

For $f\in\BM$, the analytic Fefferman--Stein decomposition gives $f=g+h$, where $g,h$ are holomorphic, $\operatorname{Re}g$ is bounded, and $\operatorname{Im}h$ is bounded; see \cite[Theorem A$'$]{CimaSchober}. Both $ig$ and $h$ have bounded imaginary parts. Applying \eqref{eq:h-two-terms} to $ig$ and $h$ expresses $g=-i(ig)$ and $h$ as linear combinations of two functions of the form $b\circ\varphi$. Combining the two representations gives at most four terms.

We also need $b\in\BM$. Since $b'(z)=1/(1-z)$, we have $|b'(z)|^2(1-|z|^2)=\frac{1-|z|^2}{|1-z|^2}=P_z(1)$, the Poisson kernel evaluated at $\zeta=1$. \revised{For an arc $I\subset\T$, let $|I|$ denote its normalized length and set
\[
 S_I=\{re^{i\theta}:e^{i\theta}\in I,\ 1-|I|<r<1\}.
\]
For every $\zeta\in\T$, the identity
$\int_0^{2\pi}P_{re^{i\theta}}(\zeta)\,d\theta=2\pi$ gives
\[
 \int_{S_I}P_z(\zeta)\,dA(z)
 \le \int_{1-|I|}^{1}\int_0^{2\pi}
 P_{re^{i\theta}}(\zeta)\,r\,d\theta\,dr
 \le 2\pi|I|.
\]
Thus $P_z(\zeta)\,dA(z)$ is a Carleson measure with a constant independent of $I$ and $\zeta$.} Hence $|b'|^2(1-|z|^2)\,dA$ is a Carleson measure, and the Carleson-measure characterization of BMOA yields $b\in\BM$.

Since $b\in\BM$ and $\BM$ is closed under composition (Lemma~\ref{lem:bmoa}), the composition orbit lies in $\BM$, so $E_b\subset E_1$; the four-term representation above gives the opposite inclusion. Thus the algebraic linear span of the composition orbit contains $\BM$, and taking quotients and closures gives $E_b=E_1$.

If $h\in H^\infty$, then along the positive real radius,
\[
 \lim_{r\to1}\frac{(b-h)(r)}{\log(1/(1-r))}=1.
\]
The radial Bloch estimate
\[
 |g(r)-g(0)|\leq \frac{\beta(g)}2\log\frac{1+r}{1-r}
\]
therefore gives $\beta(b-h)\geq2$ (divide the estimate by $\log\frac1{1-r}$ and let $r\uparrow1$; the left-hand side tends to $1$). \revised{By Lemma~\ref{lem:bmoa},
\[
 \|[b]-[h]\|_{E_1}=\|b-h\|_{*,2}\ge\beta(b-h)\ge2
 \qquad(h\in H^\infty).
\]
Hence $[b]\notin F$.}
\end{proof}
\begin{theorem}\label{thm:large}
$Z$ is a Banach space with the Bloch norm, and
\[
 \BM\subsetneq Z\subsetneq\Bloch.
\]
For every holomorphic self-map $\varphi$, $C_\varphi(Z)\subset Z$ and $\beta(f\circ\varphi)\le\beta(f)$. Disk automorphisms induce isometries on $Z/\mathbb C$.
\end{theorem}
\begin{proof}
\revised{$Z$ is complete, being a closed subspace of the Banach space $\Bloch$.} By Schwarz--Pick,
\[
 (1-|z|^2)|\varphi'(z)|\le1-|\varphi(z)|^2,
\]
so $\beta(f\circ\varphi)\le\beta(f)$. Since, by Lemma~\ref{lem:radial-growth}, $|f(\varphi(0))|\le|f(0)|+\frac{\beta(f)}2\log\frac{1+|\varphi(0)|}{1-|\varphi(0)|}$, we have $\norm{f\circ\varphi}_{\Bloch}\le M_\varphi\norm{f}_{\Bloch}$ with $M_\varphi=1+\frac12\log\frac{1+|\varphi(0)|}{1-|\varphi(0)|}$; hence $C_\varphi$ is bounded on $\Bloch$ in the full norm. Since BMOA is closed under composition, its Bloch closure $Z$ is also closed under composition. Applying the same argument to an automorphism and its inverse shows that the induced operator is an isometry.

To prove $\BM\subsetneq Z$, consider the lacunary series
\[
 f(z)=\sum_{k=1}^\infty\frac{z^{2^k}}{\sqrt{k}}.
\]
We claim that there is a constant $C$ such that
\[
 \sup_{0<r<1}(1-r^2)\sum_{k\ge1}2^k r^{2^k-1}\le C.
\]
Indeed, for $r\ge1/2$, put $t=-\log r$ and split the sum according to $2^kt\le1$ and $2^kt>1$, using geometric-series and exponential-decay estimates, respectively. The case $r<1/2$ is immediate. Thus the Bloch seminorm of \revised{the tail after the $N$th term is at most $C/\sqrt{N+1}$}, so the polynomial partial sums converge to $f$ in the Bloch norm. Hence $f\in Z$. Since $\sum 1/k=\infty$, we have $f\notin H^2$, whereas $\BM\subset H^2$, so $f\notin\BM$.

To prove $Z\subsetneq\Bloch$, let $\Phi(z)=\sum_{k\ge1}z^{2^k}$. A similar estimate gives $\Phi\in\Bloch$. If $g(z)=\sum_{n\ge0}a_nz^n\in\Bloch$, Cauchy's estimate applied to $g'$ with $r=1-1/n$ gives
\[
 |a_n|\le C_1\beta(g),\qquad n\ge2.
\]
Functions in $\BM$ belong to $H^2$, so their Taylor coefficients tend to zero. The uniform estimate above shows that this property is preserved under Bloch limits. The coefficient of $\Phi$ at each degree $2^k$ is $1$, hence $\Phi\notin Z$.
\end{proof}

\revised{It is natural to ask whether there are closed linear subspaces strictly between $W$ and $Z$ that are invariant under composition with every holomorphic self-map of $\D$.} The following theorem gives an affirmative answer. Recall that $E_0=H^\infty/\mathbb C$, $E_1=\BM/\mathbb C$ and $F=\overline{E_0}^{\,E_1}$, as defined before Theorem~\ref{thm:four-terms}.
\begin{theorem}\label{thm:X}
Define
\[
 \mathcal X=\left\{f\in\BM:\ \lim_{|z|\to1}
 \frac{|f(z)|}{\log\frac{e}{1-|z|}}=0\right\},\qquad E=\mathcal X/\mathbb C,
\]
where $E$ is equipped with the norm inherited from $E_1$. Then
\[
 F\subsetneq E\subsetneq E_1.
\]
The space $E$ is a closed subspace of $E_1$. Every holomorphic self-map of $\D$ induces a bounded composition operator on $E$, and disk automorphisms induce isometries on $E$.
\end{theorem}
\begin{proof}
Radial integration and Lemma~\ref{lem:bmoa} give, for $g\in\BM$,
\[
 |g(z)-g(0)|\le \beta(g)\operatorname{arctanh}|z|
 \le \|g\|_{*,2}\log\frac{e}{1-|z|}.
\]
\revised{Every $h\in H^\infty$ belongs to $\BM$ and satisfies
\[
 \frac{|h(z)|}{\log\frac{e}{1-|z|}}
 \le \frac{\norm{h}_\infty}{\log\frac{e}{1-|z|}}
 \longrightarrow0\qquad(|z|\to1).
\]
Hence $H^\infty\subset\mathcal X$, so $E_0\subset E$.}

\revised{To prove that $E$ is closed in $E_1$, suppose that $f_n\in\mathcal X$, $f\in\BM$, and $\|f_n-f\|_{*,2}\to0$. Put $\ell(z)=\log\frac{e}{1-|z|}$. For each fixed $n$, the radial estimate above gives
\[
 \frac{|f(z)|}{\ell(z)}
 \le \frac{|f_n(z)|}{\ell(z)}
 +\|f-f_n\|_{*,2}
 +\frac{|(f-f_n)(0)|}{\ell(z)}.
\]
Taking the upper limit as $|z|\to1$ yields
\[
 \limsup_{|z|\to1}\frac{|f(z)|}{\ell(z)}
 \le\|f-f_n\|_{*,2}.
\]
Letting $n\to\infty$ proves that $f\in\mathcal X$. Thus $E$ is closed in $E_1$.}

\revised{Since $E_0\subset E$ and $E$ is closed in $E_1$, we obtain $F=\overline{E_0}^{\,E_1}\subset E$.}

Let $\varphi:\D\to\D$ be holomorphic. Since $|\varphi(0)|<1$, put $c_\varphi:=(1-|\varphi(0)|)/2>0$; Pick's inequality $|\varphi(z)|\le\frac{|z|+|\varphi(0)|}{1+|z||\varphi(0)|}$ then yields
\[
 1-|\varphi(z)|\ge \dfrac{(1-|z|)(1-|\varphi(0)|)}{1+|z||\varphi(0)|}\ge c_\varphi(1-|z|),\qquad z\in\D.
\]
Consequently,
\[
\log\frac{e}{1-|\varphi(z)|}\le \log\frac{e}{1-|z|}+\log\frac1{c_\varphi}.
\]
If $f\in\mathcal X$ and $\varepsilon>0$, choose $r_0<1$ with $|f(w)|\le\varepsilon\log\frac{e}{1-|w|}$ for $|w|\ge r_0$; since $f$ is bounded on the disk $|w|\le r_0$, there is a constant $K_\varepsilon$ such that
\[
 |f(w)|\le K_\varepsilon+\varepsilon\log\frac{e}{1-|w|},\qquad w\in\D.
\]
Combining this with the estimate for $1-|\varphi(z)|$ obtained above, we get
\[
 \frac{|f(\varphi(z))|}{\log\frac{e}{1-|z|}}
 \le\frac{K_\varepsilon}{\log\frac{e}{1-|z|}}
 +\varepsilon\Bigl(1+\frac{\log(1/c_\varphi)}{\log\frac{e}{1-|z|}}\Bigr)
 \longrightarrow\varepsilon\qquad(|z|\to1).
\]
\revised{It follows that
\[
 \limsup_{|z|\to1}\frac{|f(\varphi(z))|}{\log\frac{e}{1-|z|}}
 \le\varepsilon.
\]
Since $\varepsilon>0$ is arbitrary, and $f\circ\varphi\in\BM$ by Lemma~\ref{lem:bmoa}, we obtain $f\circ\varphi\in\mathcal X$.} Lemma~\ref{lem:bmoa} gives boundedness and isometry for automorphisms.

The function $b(z)=\log(1/(1-z))$ belongs to $\BM$, but it does not satisfy the radial growth condition defining $\mathcal X$. Therefore $E\subsetneq E_1$.

We next construct $f\in\mathcal X$ such that $[f]\notin F$. For $n\ge2$, set
\[
 \theta_n=2^{-n},\quad \zeta_n=e^{i\theta_n},\quad
 \eta_n=2^{-3n-10},\quad \delta_n=e^{-n^3-20n},
\]
\[
 \varepsilon_n=\delta_ne^{-n},\quad r_n=1-\delta_n,\quad s_n=1-\varepsilon_n.
\]
Let $I_n$ be the arc centered at $\zeta_n$ with angular radius $\eta_n$. These arcs are pairwise disjoint. Define
\[
 f_n(z)=\log\frac{1-r_n\overline{\zeta_n}z}
 {1-s_n\overline{\zeta_n}z},\qquad f(z)=\sum_{n\ge2}f_n(z),
\]
where the logarithm is chosen to vanish at $z=0$. Since $|f_n(z)|\le\delta_n/(1-|z|)$ (see the integral representation below) and $\sum_n\delta_n<\infty$, the series converges uniformly on compact subsets. The numerator and denominator of $f_n$ lie in the right half-plane, so $|\operatorname{Im}f_n|<\pi$. \revised{If $z\ne0$ and $z/|z|\notin I_n$, then}
\[
 f_n(z)=\int_{r_n}^{s_n}\frac{\overline{\zeta_n}z}{1-t\overline{\zeta_n}z}\,dt
\]
and $|1-t\overline{\zeta_n}z|\ge c\eta_n$, which gives
\[
 |f_n(z)|\le C\frac{\delta_n}{\eta_n}.
\]
The right-hand side is summable in $n$, and each $z\ne0$ belongs to at most one of the corresponding angular regions. Hence $\operatorname{Im}f$ is bounded. Since $\operatorname{Im}f$ is a bounded harmonic function, it has boundary values in $L^\infty(\T)$; its harmonic conjugate $\operatorname{Re}f$, up to an additive constant, is the Hilbert transform of these values, and the Hilbert transform maps $L^\infty(\T)$ into $\mathrm{BMO}$ (see \cite{Garnett}). Thus $\operatorname{Re}f\in\mathrm{BMO}$, which is equivalent to $f\in\BM$.

For every $z\in\D$, the integral representation gives
\[
 |f_n(z)|\le\int_{r_n}^{s_n}\frac{dt}{1-t}=n.
\]
Set $d=1-|z|$. If $d\ge\delta_n$, the same representation gives the sharper estimate $|f_n(z)|\le\delta_n/d$. Since
\[
\frac{\delta_{n+1}}{\delta_n}=e^{-3n^2-3n-21}<\frac12,
\]
the sum of the terms with $n>N$ and $\delta_n\le d$ is at most $2$.

For the remaining terms with $n>N$ and $\delta_n>d$, we have $n^3+20n<\log(1/d)$. Thus their indices satisfy $n<C(\log(1/d))^{1/3}$ for an absolute constant $C$, and
\[
\sum_{\substack{n>N\\\delta_n>d}}|f_n(z)|
\le \sum_{n\le C(\log(1/d))^{1/3}}n
=O\bigl((\log(1/d))^{2/3}\bigr)
\qquad(d\downarrow0).
\]
For each fixed $N$, the sum of the first $N$ terms is bounded on $\D$ by a constant $C_N$. Combining the estimates above, with $L=\log(1/d)$, gives
\[
\frac{|f(z)|}{\log(e/d)}
\le \frac{C_N+2}{\log(e/d)}+C\bigl(\log(1/d)\bigr)^{-1/3},
\]
which tends to zero as $d\downarrow0$. Hence $f\in\mathcal X$.

Put $p_n=r_n\zeta_n$ and $w_n=s_n\zeta_n$. \revised{Since $w_n/|w_n|=p_n/|p_n|=\zeta_n\notin I_m$ for every $m\ne n$, the sum of the remaining terms is uniformly bounded at both points.} \revised{A direct calculation, using $1-r_n^2=2\delta_n+O(\delta_n^2)$, $1-s_n^2=2\varepsilon_n+O(\varepsilon_n^2)$ and $1-r_ns_n=\delta_n+\varepsilon_n+O(\delta_n\varepsilon_n)$, gives}
\[
 \revised{f_n(w_n)-f_n(p_n)=\log\frac{(1-r_ns_n)^2}{(1-r_n^2)(1-s_n^2)}
 =n-\log4+O(e^{-n}),}
\]
\revised{and, since all remaining terms are uniformly bounded,}
\[
 \revised{|f(w_n)-f(p_n)|\ge n-O(1).}
\]
For $h\in H^\infty$, integration along the radius joining these points gives
\[
 n-O(1)-2\|h\|_\infty
 \le |(f-h)(w_n)-(f-h)(p_n)|
 \le \beta(f-h)\int_{r_n}^{s_n}\frac{dt}{1-t^2}
 =\beta(f-h)\bigl(n/2+O(1)\bigr).
\]
Letting $n\to\infty$ shows that $\beta(f-h)\ge2$. Since $\beta(g)\le\|g\|_{*,2}$ by Lemma~\ref{lem:bmoa}, this gives $\|[f]-[h]\|_{E_1}\ge2$ for every $h\in H^\infty$, so $[f]\notin F$, and therefore $F\subsetneq E$.
\end{proof}

The preceding theorem implies
\[
 W\subsetneq\overline{\mathcal X}^{\Bloch}\subsetneq Z.
\]
The inclusion $W\subset\overline{\mathcal X}^{\,\Bloch}$ holds because $H^\infty\subset\mathcal X$, as noted in the proof of the preceding theorem.
Indeed, the function $f\in\mathcal X$ constructed in its proof satisfies $\beta(f-h)\ge2$ for every $h\in H^\infty$. Hence
\[
\operatorname{dist}_{\Bloch}(f,W)
=\inf_{h\in H^\infty}\|f-h\|_{\Bloch}\ge2,
\]
so $f\in \overline{\mathcal X}^{\Bloch }\setminus W$. Let $b(z)=\log\frac1{1-z}$. Since $b\in\BM\subset Z$, we claim that
\[
\operatorname{dist}_{\Bloch}\!\left(b,\overline{\mathcal X}^{\,\Bloch}\right)=2.
\]
To see this, for every $g\in\mathcal X$, radial growth gives $g(r)=o\!\left(\log\frac1{1-r}\right)$. Put $u=b-g$. Then
\[
|u(r)-u(0)|\le \frac{\beta(u)}2\log\frac{1+r}{1-r}.
\]
Divide by $\log\frac1{1-r}$ and let $r\uparrow1$. The left-hand side tends to $1$, so $\beta(b-g)\ge2$. Taking $g=0$ and using $b(0)=0$ and $\beta(b)=2$ gives the reverse inequality. The distance to a set equals the distance to its closure, which proves the claim.

\revised{Since $\mathcal X$ is invariant under composition with every holomorphic self-map of $\D$, and each composition operator is bounded on $\Bloch$, its Bloch closure $\overline{\mathcal X}^{\,\Bloch}$ is also invariant under every such composition operator.}

\revised{There are also closed linear subspaces strictly larger than $Z$ that are invariant under composition with every holomorphic self-map of $\D$.} Consider the Bloch-norm closure of the intersection of the Hardy and Bloch spaces,
\[
 X_2=\overline{H^2\cap\Bloch}^{\Bloch}.
\]
\begin{theorem}\label{thm:x2}
$X_2$ is a closed subspace of the Bloch space and satisfies
\[
 Z\subsetneq X_2\subsetneq\Bloch.
\]
For every holomorphic self-map $\varphi$, $C_\varphi$ is bounded on $X_2$ and $\beta(f\circ\varphi)\le\beta(f)$. Disk automorphisms induce isometric composition operators on $X_2/\mathbb C$.
\end{theorem}
\begin{proof}
Since $\BM\subset H^2\cap\Bloch$, taking Bloch closures gives $Z\subset X_2$. Littlewood's subordination principle, applied after composing with disk automorphisms as in the proof of Lemma~\ref{lem:bmoa}, shows that $C_\varphi$ is bounded on $H^2$, while Schwarz--Pick shows that it preserves $\Bloch$ and satisfies the stated seminorm estimate. Thus $C_\varphi$ preserves $H^2\cap\Bloch$. Since $C_\varphi$ is bounded on $\Bloch$ in the full norm (as in the proof of Theorem~\ref{thm:large}), it also preserves the closure $X_2$. Applying the seminorm estimate to an automorphism and its inverse gives isometry on the quotient.

To prove $X_2\setminus Z\ne\varnothing$, choose a sufficiently large integer $Q$ and set
\[
 L(w)=\sum_{k=1}^\infty w^{Q^k},\qquad
 f(z)=L\!\left(\frac{1+z}{2}\right).
\]
The lacunary-series estimate
\[
 \sum_{k\ge1}Q^k r^{Q^k-1}\le\frac{C_Q}{1-r},\qquad 0<r<1,
\]
shows that $L\in\Bloch$, and hence $f\in\Bloch$. Splitting the series according to $Q^k(1-|w|)\le1$ and $Q^k(1-|w|)>1$ gives
\[
 |L(w)|\le C_Q\log\frac{e}{1-|w|}.
\]
For $z=re^{i\theta}$, $-\pi\le\theta\le\pi$,
\[
 1-\left|\frac{1+re^{i\theta}}2\right|
 \ge c\bigl((1-r)+\theta^2\bigr).
\]
Thus $|f(re^{i\theta})|$ is dominated in $L^2(-\pi,\pi)$, uniformly in $r$, by $C_Q(1+|\log|\theta||)$, so $f\in H^2$ and hence $f\in X_2$.

To prove $f\notin Z$, for $u\in\Bloch$ and $\varepsilon>0$ set
\[
 \Omega_\varepsilon(u)=\{z\in\D:(1-|z|^2)|u'(z)|\ge\varepsilon\}.
\]
If $u\in Z$, then
\[
 \frac{\mathbf1_{\Omega_\varepsilon(u)}(z)}{1-|z|^2}\,dA(z)
\]
is a Carleson measure. Indeed, choose $g\in\BM$ with $\beta(u-g)<\varepsilon/2$. On $\Omega_\varepsilon(u)$, $(1-|z|^2)|g'(z)|\ge\varepsilon/2$, so the displayed measure is dominated by a constant multiple of $|g'(z)|^2(1-|z|^2)\,dA(z)$, which is Carleson by the BMOA characterization.

For sufficiently small $h>0$, let
\[
 S_h=\{re^{i\theta}:1-h<r<1,\ |\theta|<h\}
\]
be the Carleson square at $1$. For each integer $k$, consider the interval
\[
 I_k=[Q^{-k},2Q^{-k}].
\]
Let
\[
 m(h)=\#\{k\in\mathbb N:I_k\subset[h^2,h/10]\}.
\]
The condition $I_k\subset[h^2,h/10]$ is equivalent to $Q^{-k}\in[h^2,h/20]$. Since the ratio of the endpoints of this last interval tends to infinity as $h\downarrow0$, the number $m(h)$ tends to infinity.

Fix any such $k$, and take $z=(1-t)e^{i\theta}$ with $|\theta|<h$ and $t\in I_k$. Put $w=(1+z)/2$ and $N=Q^k$. Since $h^2\le t\le h/10$, we have $1-|w|\asymp t\asymp N^{-1}$, with constants independent of $h$ and $k$. \revised{More explicitly, $1-|w|\ge t/2$ and $1-|w|\le t+\theta^2/4\le5t/4$. Since $1\le Nt\le2$, these estimates give $|Nw^{N-1}|\ge c_0N$ for an absolute constant $c_0>0$, after restricting $h$ to be sufficiently small. The constant $c_0$ can be chosen independently of $Q$, $h$, and $k$.} The derivatives of the lower-order terms in $L$ have total modulus at most
\[
\sum_{j<k}Q^j\le\frac{N}{Q-1},
\]
while the higher-order terms have total modulus at most
\[
N\sum_{j\ge1}Q^j e^{-cQ^j}
\]
\revised{for an absolute constant $c>0$ independent of $Q$, $h$, and $k$. Choose the integer $Q$ sufficiently large} that the sum of these two bounds is less than $c_0N/2$. The triangle inequality then gives $|L'(w)|\ge c_0N/2$. Since $f'(z)=L'(w)/2$ and $1-|z|^2\asymp N^{-1}$, there is an $\varepsilon_0>0$, independent of $h$ and $k$, such that
\[
 E_{k,h}=\{(1-t)e^{i\theta}:|\theta|<h,\ Q^{-k}\le t\le2Q^{-k}\}
 \subset\Omega_{\varepsilon_0}(f)\cap S_h.
\]
\revised{Define the measure $\mu$ by
\[
 d\mu(z)=\frac{\mathbf1_{\Omega_{\varepsilon_0}(f)}(z)}{1-|z|^2}\,dA(z).
\]
The sets $E_{k,h}$ are pairwise disjoint and lie in $\Omega_{\varepsilon_0}(f)$.} For small $t$, $1-|z|^2\asymp t$ and $dA(z)\asymp dt\,d\theta$. Therefore
\[
\begin{aligned}
\mu(E_{k,h})
&=\int_{E_{k,h}}\frac{dA(z)}{1-|z|^2}\\
&\ge c\int_{-h}^{h}\int_{Q^{-k}}^{2Q^{-k}}\frac{dt}{t}\,d\theta\\
&=2ch\log2.
\end{aligned}
\]
Summing over the $m(h)$ admissible indices yields
\[
\frac{\mu(S_h)}h\ge c_1m(h)\longrightarrow\infty\qquad(h\downarrow0).
\]
Thus $\mu$ is not a Carleson measure, so $f\notin Z$. Therefore $Z\subsetneq X_2$.
Finally, $X_2\subsetneq\Bloch$. If $g(z)=\sum_{n\ge0}a_nz^n\in H^2\cap\Bloch$, then $a_n\to0$. The coefficient estimate $|a_n|\le C\beta(g)$ shows that this property is preserved under Bloch limits. Hence every function in $X_2$ has Taylor coefficients tending to zero. The coefficient of $L$ at degree $Q^k$ is always $1$, so $L\notin X_2$; since $L\in\Bloch$, this shows that $X_2\subsetneq\Bloch$.
\end{proof}

The BMOA decomposition theorem gives the following criterion for a closed subspace invariant under composition to contain $Z$.
\begin{theorem}\label{thm:bloch-necessary-log}
Let $X$ be a closed linear subspace of $\Bloch$ that is closed under composition with every holomorphic self-map of $\D$. Then
\[
 b\in X\quad\Longleftrightarrow\quad Z\subset X.
\]
\end{theorem}
\begin{proof}
If $Z\subset X$, then $b\in\BM\subset Z$, so $b\in X$.

Conversely, suppose that $b\in X$. Since constant self-maps are holomorphic self-maps of $\D$, the constant $b(a)$ belongs to $X$ for every $a\in\D$; taking $a\neq0$ shows that $X$ contains a nonzero constant, hence $\mathbb C\subset X$ by linearity. Let $h$ be holomorphic with bounded imaginary part. Choose $t>0$ so that $|\operatorname{Im}(th)|<\pi/2$, and set
\[
 \varphi=\frac{e^{th}-1}{e^{th}+1}.
\]
Since $e^{th}$ has positive real part, $\varphi$ is a holomorphic self-map of $\D$, and the argument of Theorem~\ref{thm:four-terms} shows that
\[
 \revised{b\circ\varphi-b\circ(-\varphi)=th.}
\]
By composition invariance and linearity, and since constants belong to $X$, this gives $h\in X$. If a holomorphic function $g$ has bounded real part, then $ig$ has bounded imaginary part, so $g\in X$.

The analytic Fefferman--Stein decomposition says that every $f\in\BM$ is the sum of a holomorphic function with bounded real part and a holomorphic function with bounded imaginary part; see \cite[Theorem A$'$]{CimaSchober} and \cite{FeffermanStein}. Hence $\BM\subset X$. Since $X$ is closed in the Bloch norm, $Z\subset X$.
\end{proof}

\subsection*{Data availability statement}
No datasets were generated or analyzed during the current study.

\subsection*{Conflicts of interest}
The authors declare that they have no competing interests.

\textbf{Acknowledgments.}
G.~Cao was supported by the National Natural Science Foundation of China (Grant No.~12071155).
L.~He was supported by the National Natural Science Foundation of China (Grant No.~12371127).

\noindent Cao: \texttt{guangfucao@163.com}

\noindent He: \texttt{helichangsha1986@163.com}

\noindent Zhang: \texttt{zsq0225@163.com}

\end{document}